\documentclass[11pt]{article}

\usepackage[margin=1.1in]{geometry}
\usepackage{amsmath,amssymb,amsthm}
\usepackage{enumitem}
\usepackage{microtype}
\usepackage{graphicx}
\usepackage{tikz}
\usetikzlibrary{arrows.meta,calc,decorations.markings}
\usepackage[hidelinks]{hyperref}

\DeclareMathOperator{\interior}{int}

\newcommand{\figurescale}{.85}

\newtheorem{theorem}{Theorem}[section]
\newtheorem{lemma}[theorem]{Lemma}
\newtheorem{claim}[theorem]{Claim}
\newtheorem{proposition}[theorem]{Proposition}
\newtheorem{corollary}[theorem]{Corollary}
\newtheorem{question}[theorem]{Question}

\title{Decomposing planar graphs of girth at least $5$ into a forest and a subcubic forest}

\author{Ilkyoo Choi\thanks{Department of Mathematics, Hankuk University of Foreign Studies, Yongin-si, Gyeonggi-do, Republic of Korea.
Discrete Mathematics Group, Institute for Basic Science (IBS), Daejeon, Republic of Korea.
Center for AI and Natural Sciences, Korea Institute for Advanced Study (KIAS), Seoul, Republic of Korea.
\texttt {ilkyoo@hufs.ac.kr}
}
\and Hojin Chu\thanks{School of Computational Sciences, Korea Institute for Advanced Study, Seoul, Republic of Korea. \texttt{hojinchu@kias.re.kr}}
\and Jeong Han Kim\thanks{School of Computational Sciences, Korea Institute for Advanced Study, Seoul, Republic of Korea. \texttt{jhkim@kias.re.kr}}
\and Kamil Sieniawski\thanks{Independent researcher, Pozna\'n, Poland. \texttt{research@sieniawski.dev}}}

\date{\today}

\begin{document}

\maketitle

\begin{abstract}
We prove that the edges of every planar graph of girth at least $5$ can be partitioned into two forests, one of which is subcubic. This settles the last open case of a problem posed by He et al.~[\href{https://doi.org/10.1002/jgt.10069}{J. Graph Theory \textbf{41} (2002), 307--317}].
Moreover, if the graph is connected with a fixed embedding in the plane, then we can choose the forest with no degree restriction to be a spanning tree that contains every edge incident with either of two prescribed vertices on a common face.
We also answer two related questions in the negative, one posed by Mies and the other by Merker and Postle.
\end{abstract}
% \noindent\textit{2020 Mathematics Subject Classification.} Primary 05C70, Secondary 05C10.
% \noindent\textit{Keywords.} planar graph, girth, edge decomposition, subcubic forest, spanning tree, star forest.

\section{Introduction}\label{sec:intro}

Graphs are finite and simple, which means no loops and no parallel edges.
Given a graph $G$, let $V(G), E(G), \Delta(G)$ denote the vertex set, edge set, maximum degree, respectively, of $G$.
A plane graph is a \emph{pentangulation} if every face is bounded by a $5$-cycle.

By Euler's formula and the Nash-Williams Arboricity Theorem~\cite{NW}, the edges of every planar graph with no $3$-cycles can be partitioned into two forests $F$ and $H$.
It is natural to ask whether $H$ can be chosen to have bounded maximum degree.
A weaker version of this question allows $H$ to contain cycles.
The central motivating question of this paper is the following: for a given $g$, what is the minimum $\sigma(g)$ such that every planar graph $G$ of girth at least $g$ has a forest $F$ such that $\Delta(G-E(F))\leq \sigma(g)$?
In 2002, He et al.~\cite{HHLSWZ} asked for the exact value of $\sigma(g)$ for each $g\ge5$.
They also observed that the restriction of $g\ge5$ is necessary.
Indeed, as noted by Borodin et al.~\cite{BIKS}, the graph obtained by removing the edges of any forest in $K_{2,t}$ has at least $t-1$ edges, so the remaining graph has a vertex of degree at least $\frac{t-1}{2}$.

For $g\ge8$, the edges left after deleting a suitable forest form a matching~\cite{MOMRZ,WZ}, so $\sigma(g)=1$. Bassa et al.~\cite{Bassa} and Montassier et al.~\cite{MOMRZ} gave examples of girth $6$ and $7$, respectively, where deleting the edges of any forest leaves a vertex of degree at least $2$.
Gon\c{c}alves~\cite{Goncalves} showed that for girth at least $7$, there is a forest whose deletion leaves a linear forest, and Montassier et al.~\cite{MOMRZ} extended this to girth at least $6$. Thus $\sigma(6)=\sigma(7)=2$.

For planar graphs of girth at least $5$, He et al.~\cite{HHLSWZ} proved that there is a forest whose deletion leaves a graph of maximum degree at most $4$. Kim et al.~\cite{KKWWZ} showed that the remaining edges can also be required to form a forest.
Montassier et al.~\cite{MOMRZ} constructed a planar graph of girth $5$ that cannot be decomposed into a forest and a linear forest. In fact, their counting argument shows that deleting any forest leaves a vertex of degree at least $3$.
Thus $\sigma(5)$ was the only undetermined value, with $3\le \sigma(5)\le4$.

In fact, Euler's formula and the Nine Dragon Tree Theorem~\cite{JY}, originally conjectured in~\cite{MOMRZ}, imply the aforementioned sharp upper bounds on $\sigma(g)$ for all $g\geq 6$.
For $g=5$, the same argument gives only $\sigma(5)\le4$.
To prove $\sigma(5)\leq 3$ this way, we would need $\frac{|E(H)|}{|V(H)|-1}\le\frac{8}{5}$ for every subgraph $H$ with $|V(H)|\geq 2$.
However, there are arbitrarily large pentangulations of girth $5$. Each pentangulation $G$ of girth $5$ has $\frac{5(|V(G)|-2)}{3}$ edges, so $\frac{|E(G)|}{|V(G)|-1}$ tends to $\frac{5}{3}>\frac{8}{5}$ as $|V(G)|$ tends to infinity.

By a different method, we prove that $\sigma(5)=3$, and moreover that the remaining edges can be chosen to form a (subcubic) forest.

\begin{theorem}\label{thm:main}
If $G$ is a planar graph of girth at least $5$, then $E(G)$ can be partitioned into two forests $F$ and $H$ with $\Delta(H)\le3$.
Moreover, if $G$ is connected, then $F$ can be chosen to be a spanning tree of $G$.
\end{theorem}

Thus requiring $G-E(F)$ to be a forest leaves $\sigma(g)$ unchanged for every $g\ge5$. For a connected plane graph, we can also require two prescribed vertices on a common face to be isolated in $H$.

\begin{corollary}\label{cor:cofacial}
Let $G$ be a connected plane graph of girth at least $5$, and let $u$ and $v$ be distinct vertices on a common face.
Then $E(G)$ can be partitioned into a spanning tree $T$ and a subcubic forest $H$ such that every edge incident with $u$ or $v$ belongs to $T$.
\end{corollary}

We now consider related directions where second forest $H$ has a different restriction. 
Mies and Moore~\cite{MM23} showed that the edges of every planar graph of girth at least $5$ can be partitioned into two forests $F$ and $H$ such that each component of $H$ has at most five edges. They~\cite{MM24} later improved this bound to four, which still allows $K_{1,4}$ as a component of $H$. 
Mies~\cite{Mies} asked if a bound of three is possible. 
% A bound of three would force $H$ to be subcubic.

\begin{question}[Mies~\cite{Mies}]\label{q:three}
Can the edges of every planar graph of girth at least $5$ be partitioned into two forests $F$ and $H$ such that each component of $H$ has at most three edges?
\end{question}

The next question is by Merker and Postle~\cite{MP}, who asked whether $H$ can be chosen to be a star forest, with no bound on the size of its components. 
Kim et al.~\cite{KKWWZ} proved that such a partition is possible for planar graphs with girth at least $6$.

\begin{question}[Merker and Postle~\cite{MP}]\label{q:star}
Can the edges of every planar graph of girth $5$ be partitioned into a forest and a star forest?
\end{question}

We answer both questions in the negative. In particular, the bound of four edges per component is best possible.

We prove Theorem~\ref{thm:main} in the next two sections. In Section~\ref{sec:prelim}, we provide some groundwork that will be useful, including reducing the problem to pentangulations of girth $5$.
We also recall the weighted orientations of Bernardi and Fusy~\cite{BF}.
In Section~\ref{sec:proof}, we partition the edges of a pentangulation of girth $5$ into a spanning tree $T$ and a forest $R$.
We then adapt an edge exchange used by Mies and Moore~\cite{MMOverfull} to show that $R$ can be chosen to be subcubic.
In Section~\ref{sec:remarks}, we prove Corollary~\ref{cor:cofacial} and give the two counterexamples.
We end this section with some notation and definitions.

We use mostly standard graph terminology~\cite{Diestel}. 
For convenience, the girth of a forest is infinity, and we identify an edge set with the corresponding spanning subgraph.
Given a face $f$ of a plane graph $H$, let $\ell_H(f)$ denote the (boundary) length of $f$, counting a cut-edge twice.
For a cycle $C$, let $\interior(C)$ be the bounded component of $\mathbb{R}^2\setminus C$.
For a plane graph $G$ and an open region $U$, let $V_G(U)$ consist of the vertices in $U$ and let $E_G(U)$ consist of the edges with interiors in $U$, even if both ends lie on the boundary of $U$.
In a plane graph, vertices and edges on the outer face are \emph{outer}. All other vertices and edges are \emph{inner}.

\section{Preliminaries}\label{sec:prelim}

We reduce Theorem~\ref{thm:main} to the following statement.

\begin{theorem}\label{thm:pent}
If $G$ is a pentangulation of girth $5$, then $G$ has a spanning tree $T$ such that the edges in $E(G)\setminus E(T)$ form a forest of maximum degree at most $3$.
\end{theorem}

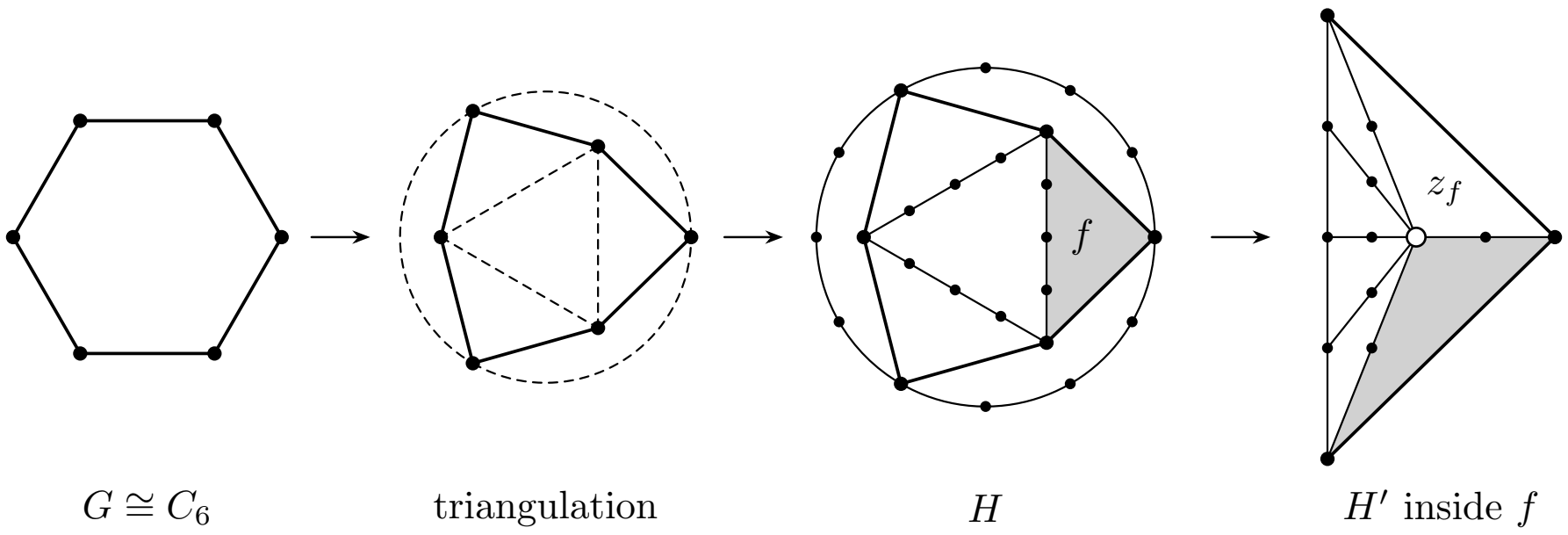
\begin{figure}
\centering
\scalebox{\figurescale}{%
\begin{tikzpicture}[
  line cap=round,line join=round,
  original/.style={line width=.82pt},
  added/.style={line width=.49pt},
  vertex/.style={circle,fill=black,inner sep=0pt,minimum size=3.6pt},
  division/.style={vertex,minimum size=2.75pt},
  face vertex/.style={circle,draw=black,fill=white,line width=.6pt,
                      inner sep=0pt,minimum size=4.7pt}]
  \foreach \stage/\offset/\radius/\inner in {1/0/1.19/1,2/3.53/1.29/.72,3/7.43/1.50/.72}{
    \begin{scope}[shift={(\offset,0)},scale=\radius]
      \foreach \i in {0,1,2}{
        \coordinate (u\i) at ({120+120*\i}:1);
        \coordinate (v\i) at ({180+120*\i}:\inner);
      }
      \ifnum\stage=3
        \fill[black!18] (v1) -- (u2) -- (v2) -- cycle;
        \node[inner sep=0pt] at (.57,0) {\small $f$};
      \fi
      \ifnum\stage=2
        \tikzset{added/.append style={dash pattern=on 2.2pt off 1.8pt}}
      \fi
      \foreach \i in {0,1,2}{
        \pgfmathtruncatemacro{\j}{mod(\i+1,3)}
        \draw[original] (u\i) -- (v\i) -- (u\j);
        \ifnum\stage>1
          \draw[added] (v\i) -- (v\j);
          \draw[added] (u\i) arc[start angle=120+120*\i,
                                 end angle=240+120*\i,radius=1];
        \fi
        \ifnum\stage=3
          \foreach \k in {1,2,3}{
            \path (v\i) -- node[division,pos=\k/4] {} (v\j);
            \node[division] at ({120+120*\i+30*\k}:1) {};
          }
        \fi
        \node[vertex] at (u\i) {};
        \node[vertex] at (v\i) {};
      }
    \end{scope}
  }
  \coordinate (mid) at ($(v1)!.5!(v2)$);
  \coordinate (p3) at (10.46,0);
  \foreach \i/\corner in {0/u2,1/v2,5/v1}
    \coordinate (p\i) at ($(p3)+2.1*(\corner)-2.1*(mid)$);
  \coordinate (p2) at ($(p1)!.25!(p5)$);
  \coordinate (p4) at ($(p1)!.75!(p5)$);
  \coordinate (z) at ($(p3)!.39!(p0)$);
  \fill[black!18] (z) -- (p5) -- (p0) -- cycle;
  \draw[original] (p5) -- (p0) -- (p1);
  \draw[added] (p1) -- (p5);
  \foreach \i in {0,...,5}
    \draw[added] (z) -- node[division,midway] {} (p\i);
  \foreach \i in {5,0,1} \node[vertex] at (p\i) {};
  \foreach \i in {2,3,4} \node[division] at (p\i) {};
  \node[face vertex] at (z) {};
  \node at ($(z)+(57:.48)$) {\small $z_f$};
  \foreach \x in {1.715,5.375,9.695}
    \draw[-{Stealth[length=4.5pt]},line width=.55pt] (\x-.26,0) -- (\x+.26,0);
  \foreach \x/\titletext in {0/{$G\cong C_6$},3.53/{triangulation},7.43/{$H$},11.468/{$H'$ inside $f$}}
    \node[font=\small,inner sep=0pt] at (\x,-2.40) {\titletext};
\end{tikzpicture}%
}
\caption{Extending $G\cong C_6$ to a pentangulation $H'$. Each dashed edge becomes a path of length $4$ in $H$. The last drawing shows how the six paths of length $2$ from $z_f$ divide the shaded face $f$ of $H$ into six pentagons.}
\label{fig:pentangulation-extension}
\end{figure}

\begin{proof}[Proof of Theorem~\ref{thm:main} assuming Theorem~\ref{thm:pent}]
We may assume that $|V(G)|\ge3$, since otherwise $G$ is a forest. Extend a plane embedding of $G$ to a triangulation on the same vertex set. Let $H$ be obtained by replacing each added edge by a path of length $4$.
Since the triangulation is $2$-connected, so is $H$. Since the internal vertices of each added path have degree $2$ in $H$, every cycle of $H$ not contained in $G$ uses all four edges of such a path and at least one more edge. Thus $H$ has girth at least $5$.

Since $H$ is $2$-connected, the boundary of each face of $H$ is a cycle. In each face $f$ of $H$, including the outer face, place a vertex $z_f$ and join it to every vertex on the boundary of $f$. Subdivide each new edge once, and let $H'$ be the resulting plane graph (see Figure~\ref{fig:pentangulation-extension}).
For each edge $uv$ on the boundary of $f$, the edge $uv$ and the two paths of length $2$ from $z_f$ to $u$ and $v$ bound a face of $H'$.
Thus every face of $H'$ is a pentagon. Every cycle of $H'$ not contained in $H$ passes through some $z_f$ and hence contains two paths of length $2$ from $z_f$ to distinct boundary vertices and at least one more edge. Thus $H'$ has girth $5$.

By Theorem~\ref{thm:pent}, $E(H')$ can be partitioned into a spanning tree and a subcubic forest. Restricting this partition to $E(G)$, we obtain a forest $F$ and a subcubic forest $R$. If $G$ is connected and $F$ is disconnected, then some edge $e$ of $R$ joins two components of $F$.
Moving $e$ from $R$ to $F$ reduces the number of components of $F$ by $1$ without creating a cycle. Repeating this step, we obtain a spanning tree of $G$ and a subcubic forest.
\end{proof}

The following counting lemma will be useful in the proof of Theorem~\ref{thm:pent}.

\begin{lemma}\label{lem:region}
If $f$ is a face of a nonempty connected subgraph $H$ of a pentangulation $G$, then $3|E_G(f)|=5|V_G(f)|+\ell_H(f)-5$.
\end{lemma}
\begin{proof}
Obtain $H_f$ from $H$ by adding the vertices in $V_G(f)$ and the edges in $E_G(f)$.
Since $G$ is connected, each vertex in $V_G(f)$ has a path to $H$ whose edges lie in $E_G(f)$. Thus $H_f$ is connected.
Let $r$ be the number of faces of $G$ contained in $f$. The edges in $E_G(f)$ divide $f$ into these $r$ faces, so $H_f$ has $r-1$ more faces than $H$. Subtracting Euler's formula for $H$ from that for $H_f$, we obtain $|V_G(f)|-|E_G(f)|+(r-1)=0$. Each of the $r$ faces has boundary length $5$. In the sum of their boundary lengths, each edge in $E_G(f)$ is counted twice and the boundary of $f$ contributes $\ell_H(f)$. Hence
$5\bigl(1+|E_G(f)|-|V_G(f)|\bigr)=5r=2|E_G(f)|+\ell_H(f)$,
which gives the desired equality.
\end{proof}

We use the following lemma to extend a forest to a spanning tree and to orient the remaining edges.

\begin{lemma}\label{lem:extend}
Let $H$ be a connected graph whose edge set is partitioned into two forests $F_1$ and $F_2$. Suppose that $F_1$ is oriented so that every vertex has indegree at most $1$. Then $H$ has a spanning tree $T$ containing $F_1$ such that $H-E(T)$ admits an orientation in which the outdegree of each vertex is at most its indegree in $F_1$.
\end{lemma}

\begin{proof}
Each component of $F_1$ on $n$ vertices has $n-1$ edges. Since its indegrees sum to $n-1$ and each is at most $1$, exactly one vertex $s$ has indegree $0$.
Let $s$ be the root.
On any path starting at $s$, the first edge leaves $s$, and each later edge must leave the vertex already entered by the preceding edge.
Thus all edges point away from $s$.
Order the edges of each component by nondecreasing distance from the root to their heads.
For each edge $u\to v$ of $F_1$, every other edge of $F_1$ incident with $v$ leaves $v$ and comes later in this order.

Start with $T=F_2$ and add the edges of $F_1$ in this order.
If adding $u\to v$ creates a cycle $C$, then let $vw$ be the other edge of $C$ incident with $v$.
Since no earlier edge of $F_1$ is incident with $v$, the edge $vw$ belongs to $F_2$. Delete $vw$ from $T$ and orient it from $v$ to $w$.

After each step, $T$ is a forest containing every edge of $F_1$ added so far. Two vertices that are connected in $T$ stay connected at later steps, since we delete edges only on cycles. Every edge of $H$ belongs to $T$ at some step, so its endpoints are connected in the final $T$. As $H$ is connected, the final $T$ is a spanning tree containing $F_1$. The edges of $H-E(T)$ are exactly the deleted edges.
We orient a deleted edge away from $v$ only when we add an edge of $F_1$ entering $v$, and we orient at most one deleted edge at each step. Hence the outdegree of $v$ in $H-E(T)$ is at most its indegree in $F_1$, which is at most $1$.
\end{proof}

We next recall the $d/(d-2)$-orientations of Bernardi and Fusy~\cite{BF}. For an integer $d\ge3$, a \emph{face-rooted $d$-angulation} is a connected plane graph in which every face has length $d$ with a distinguished outer face.
A \emph{$d/(d-2)$-orientation} $O$ of a face-rooted $d$-angulation assigns a nonnegative integer weight $w_O(v,e)$ to each pair $(v, e)$ where $e$ is an edge incident with a vertex $v$, subject to the following:
\begin{enumerate}[label=\textup{(\roman*)}]
\item For each edge $e=uv$, $w_O(u,e)+w_O(v,e)$ is $d-2$ if $e$ is inner and $1$ if $e$ is outer.
\item For each vertex $v$, $\sum_{e:v\in e}w_O(v,e)$ is $d$ if $v$ is inner and $1$ if $v$ is outer.
\end{enumerate}

\begin{figure}
\centering
\scalebox{\figurescale}{%
\begin{tikzpicture}[
  scale=.92,line cap=round,line join=round,
  outer edge/.style={line width=.8pt},
  inner edge/.style={line width=.55pt},
  one way/.style={>={Triangle[length=5.6pt,width=5pt]},postaction={decorate},
    decoration={markings,mark=at position .55 with {\arrow{>}}}},
  two way/.style={>={Triangle[length=5pt,width=4.8pt]},postaction={decorate},
    decoration={markings,mark=at position .30 with {\arrowreversed{>}},
      mark=at position .70 with {\arrow{>}}}},
  vertex/.style={circle,fill=black,inner sep=0pt,minimum size=3.4pt},
  weight/.style={rectangle,draw=black!80,fill=white,line width=.35pt,
    minimum width=8.6pt,minimum height=9pt,inner sep=0pt,outer sep=0pt,
    font=\scriptsize}]
  \newcommand{\drawExampleEdge}[5]{%
    \ifnum\panel=1
      \draw[#1] (#2) -- node[weight,pos=.26] {$#4$}
                         node[weight,pos=.74] {$#5$} (#3);
    \else
      \ifnum#4=0
        \draw[#1,one way] (#2) -- (#3);
      \else
        \draw[#1,two way] (#2) -- (#3);
      \fi
    \fi}
  \foreach \panel/\offset/\titletext in {1/0/{(a) Weights},2/6.4/{(b) Orientation}}{
    \begin{scope}[shift={(\offset,0)}]
      \foreach \i in {0,...,4}
        \coordinate (q\i) at ({90-72*\i}:2.24cm);
      \coordinate (x) at (0,.50);
      \coordinate (y) at (.73,-.65);
      \coordinate (z) at (-.73,-.65);
      \foreach \a/\b in {q0/q1,q1/q2,q2/q3,q3/q4,q4/q0}
        {\drawExampleEdge{outer edge}{\a}{\b}{0}{1}}
      \foreach \a/\b in {q0/x,q2/y,q3/z}
        {\drawExampleEdge{inner edge}{\a}{\b}{0}{3}}
      \foreach \a/\b in {x/y,x/z}
        {\drawExampleEdge{inner edge}{\a}{\b}{1}{2}}
      \foreach \v in {q0,q1,q2,q3,q4,x,y,z}
        \node[vertex] at (\v) {};
      \node at (0,-2.32) {\titletext};
    \end{scope}
  }
  \draw[-{Stealth[length=4pt]},line width=.5pt] (2.93,.20) -- (3.47,.20);
\end{tikzpicture}%
}
\caption{A minimal $5/3$-orientation $O$. Each square in (a) gives $w_O(v,e)$ for an endpoint $v$ of $e$.}
\label{fig:minimal-orientation}
\end{figure}
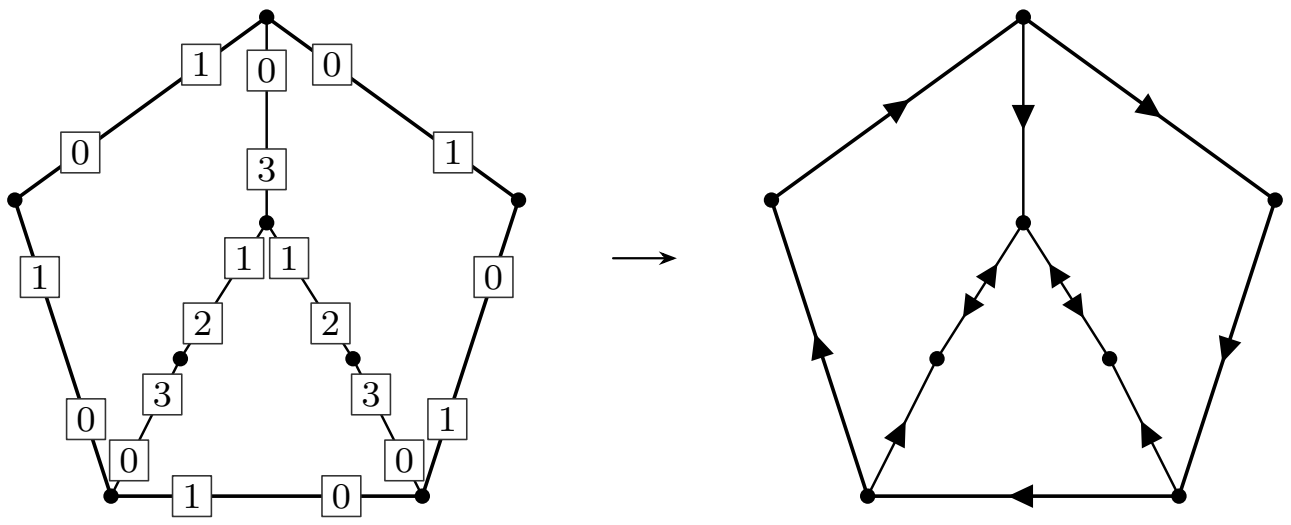

An edge $e=uv$ can be traversed from $u$ to $v$ if and only if it points toward $v$, that is, if $w_O(v,e)>0$. It is \emph{1-way} if it can be traversed in exactly one direction and \emph{2-way} if it can be traversed in both directions (see Figure~\ref{fig:minimal-orientation}).

The orientation $O$ is \emph{minimal} if no cycle can be traversed counterclockwise. Bernardi and Fusy~\cite{BF} showed that if a $d/(d-2)$-orientation exists, then there is a unique minimal one.
They also proved the following theorem.

\begin{theorem}[\cite{BF}]\label{thm:bf-orientation}
A face-rooted $d$-angulation admits a $d/(d-2)$-orientation if and only if its girth is $d$. In the minimal such orientation, the boundary of the outer face is a clockwise directed~cycle.
\end{theorem}

\section{Edge partitions of pentangulations}\label{sec:proof}

In this section, we prove Theorem~\ref{thm:pent}. Let $G$ be a pentangulation of girth $5$.
In Section~\ref{subsec:initial}, we use a minimal $5/3$-orientation of $G$ to obtain an initial partition of $E(G)$.
In Section~\ref{subsec:exchanges}, we adapt an edge exchange idea of Mies and Moore~\cite{MMOverfull} to modify the partition into the one required.

\subsection{The initial partition}\label{subsec:initial}

By Theorem~\ref{thm:bf-orientation}, $G$ has a unique minimal $5/3$-orientation $O$, which we use to obtain the following initial partition of $E(G)$.

\begin{proposition}\label{prop:initial}
Let $G$ be a pentangulation of girth $5$, let $O$ be its minimal $5/3$-orientation, and let $q$ be an outer edge of $G$. Then $E(G)$ can be partitioned into a spanning tree $T_0$ and a forest $R_0$ whose only outer edge is $q$.
Moreover, $R_0-q$ has an orientation in which every vertex has outdegree at most $1$ and every vertex $v$ of outdegree $1$ is incident with an edge $e$ of $T_0$ such that $w_O(v,e)=3$.
\end{proposition}

\begin{proof}
Let $Q$ be the cycle bounding the outer face of $G$. By Theorem~\ref{thm:bf-orientation}, $Q$ is directed clockwise in $O$.
At each outer vertex $v$, the edge of $Q$ entering $v$ has weight $1$. Since the weights at $v$ sum to $1$, each inner edge incident with $v$ has weight $0$ at $v$.

For $i\in\{1,2\}$, let $G_i$ be the spanning subgraph of $G$ consisting of the $i$-way inner edges of $O$. We orient each edge of $G_1$ as in $O$. If $u\to v$ is an edge of $G_1$, then $w_O(u,uv)=0$ and $w_O(v,uv)=3$. Each edge of $G_2$ has weights $1$ and $2$ at its ends.
In particular, each outer vertex has indegree $0$ in $G_1$ and is isolated in $G_2$.

\begin{claim}\label{clm:one-two}
$G_2$ is a forest.
Each vertex has indegree at most $1$ in $G_1$. Each component of $G_1$ contains at most one cycle, and every such cycle is directed clockwise.
\end{claim}

\begin{proof}
If $G_2$ contains a cycle, then we can traverse it counterclockwise since every edge of $G_2$ is 2-way, which contradicts the minimality of $O$. Thus $G_2$ is a forest.
Each edge of $G_1$ has weight $3$ at its head. Since the weights at each vertex sum to at most $5$, each vertex has indegree at most $1$ in $G_1$.
Summing the indegrees in a component $P$ of $G_1$ gives $|E(P)|\le|V(P)|$, so $P$ contains at most one cycle. On such a cycle each vertex has indegree $1$, so the cycle is directed.
By the minimality of $O$, it is directed clockwise.
\end{proof}

Let $C$ be a cycle of $G_1$, and let $f=\interior(C)$. Each vertex of $C$ is inner since it has indegree $1$ in $G_1$.
For each edge $e=uv$ in $E_G(f)$, we have $w_O(u,e)+w_O(v,e)=3$. For each $v\in V_G(f)$, all edges incident with $v$ belong to $E_G(f)$, and their weights at $v$ sum to $5$ since $v$ is inner. Thus the sum of $w_O(v,e)$ over all incident pairs $(v,e)$ with $v\in V(C)$ and $e\in E_G(f)$ is $3|E_G(f)|-5|V_G(f)|=|V(C)|-5$ by Lemma~\ref{lem:region} applied to $H=C$.
Since this sum is less than $|V(C)|$ and the weights are nonnegative integers, some $x_C\in V(C)$ satisfies $w_O(x_C,e)=0$ for every edge $e\in E_G(f)$ incident with $x_C$. Each edge of $G_2$ has positive weight at both ends, so no edge of $E_{G_2}(f)$ is incident with $x_C$.
For each cycle $C$ of $G_1$, mark the edge $y_C\to x_C$ of $C$. Let $M$ be the set of marked edges.

\begin{claim}\label{clm:marked}
The edges in $E(G_2)\cup M$ form a forest.
\end{claim}

\begin{proof}
Suppose to the contrary that $E(G_2)\cup M$ contains a cycle $D$. Let $\mathcal C$ consist of the cycles of $G_1$ whose marked edges lie on $D$. Since $G_2$ is a forest, $\mathcal C\ne\emptyset$. Let $H$ be the union of $D$ and the cycles in $\mathcal C$. Each cycle in $\mathcal C$ shares an edge with $D$, so $H$ is $2$-connected.

By Claim~\ref{clm:one-two}, the cycles in $\mathcal C$ are vertex-disjoint. Choose $C\in\mathcal C$ with $\interior(C)$ maximal under inclusion. Then $C$ lies outside all other cycles in $\mathcal C$.
Let $e$ be the edge of $D$ at $x_C$ other than $y_Cx_C$. Since $y_Cx_C$ is the only marked edge at $x_C$, $e$ belongs to $G_2$. By the choice of $x_C$, the interior of $e$ lies outside $C$. It also lies outside every other cycle in $\mathcal C$ since $x_C$ lies outside each such cycle and $e$ crosses none of them.

Let $f$ be the face of $H$ incident with $e$ and contained in $\interior(D)$. The interior of $e$ lies outside each cycle in $\mathcal C$, and $f$ cannot cross any of these cycles. Thus $f$ lies outside each of them. Since $H$ is $2$-connected, the boundary of $f$ is a cycle.
Each edge $u\to v$ of $G_1$ on the boundary of $f$ lies on a cycle $C'\in\mathcal C$. Since $C'$ is directed clockwise and $f$ lies outside $C'$, traversing $uv$ from $u$ to $v$ keeps $\interior(C')$ on the right and $f$ on the left. All remaining edges on the boundary of $f$ belong to $G_2$ and are 2-way. Thus we can traverse the boundary of $f$ counterclockwise, contradicting the minimality of $O$.
\end{proof}

\begin{figure}
\centering
\scalebox{\figurescale}{%
\begin{tikzpicture}[
  line cap=round,line join=round,
  ghost/.style={black!28,line width=.45pt},
  edge/.style={line width=.70pt},
  bold edge/.style={line width=1.6pt},
  direct/.style={>={Triangle[length=4.9pt,width=4.7pt]},postaction={decorate},
    decoration={markings,mark=at position .59 with {\arrow{>}}}},
  forest/.style={line width=.85pt,dash pattern=on 2.3pt off 2.25pt},
  vertex/.style={circle,fill=black,inner sep=0pt,minimum size=3.3pt},
  lab/.style={font=\small,inner sep=0pt}]
  \foreach \panel/\offset/\titletext in {1/0/{(a) $G_1$},2/5.48/{(b) $F_2$},3/10.96/{(c) Initial partition}}{
    \begin{scope}[shift={(\offset,0)}]
      \foreach \i in {0,...,4}{
        \coordinate (q\i) at ({90-72*\i}:2.45);
        \coordinate (v\i) at ({90-72*\i}:1.72);
        \coordinate (u\i) at ({54-72*\i}:1.61);
        \coordinate (c\i) at ({54-72*\i}:1.04);
      }
      \foreach \i in {0,...,4}{
        \pgfmathtruncatemacro{\j}{mod(\i+1,5)}
        \ifnum\panel=1
          \draw[ghost] (q\i)--(q\j) (v\j)--(u\i)--(c\i);
        \fi
        \ifnum\panel=2
          \draw[ghost] (q\i)--(v\i)--(u\i) (c\i)--(c\j);
          \ifnum\i=2 \draw[ghost] (q2)--(q3);\else \draw[edge] (q\i)--(q\j);\fi
        \fi
      }
      \foreach \i in {0,...,4}{
        \pgfmathtruncatemacro{\j}{mod(\i+1,5)}
        \ifnum\panel=1
          \draw[edge,direct] (q\i)--(v\i);
          \draw[edge,direct] (v\i)--(u\i);
          \ifnum\i=4
            \draw[bold edge,direct] (c4)--(c0);
          \else
            \draw[edge,direct] (c\i)--(c\j);
          \fi
        \fi
        \ifnum\panel=2
          \draw[edge] (v\j)--(u\i)--(c\i);
          \ifnum\i=4 \draw[bold edge] (c4)--(c0);\fi
        \fi
        \ifnum\panel=3
          \draw[edge] (q\i)--(v\i)--(u\i);
        \fi
      }
      \ifnum\panel=3
        \draw[edge] (q2)--(q1)--(q0)--(q4)--(q3) (c0)--(c1)--(c2)--(c3) (u2)--(c2);
        \draw[bold edge] (c3)--(c4);
        \draw[forest,bold edge,direct,dash pattern=on 3.4pt off 3.15pt] (c4)--(c0);
        \draw[forest] (q2)--(q3);
        \foreach \a/\b in {v0/u4,v1/u0,v2/u1,u0/c0,u1/c1,u2/v3,c3/u3,v4/u3,u4/c4}
          \draw[forest,direct] (\a)--(\b);
      \fi
      \foreach \i in {0,...,4}{
        \foreach \a in {q,v,u,c}
          \node[vertex] at (\a\i) {};
      }
      \node[lab] at (-.37,.485) {$y_C$};
      \node[lab] at (.37,.485) {$x_C$};
      \node[lab] at (-.555,-.22) {$z_C$};
      \ifnum\panel=1 \node[lab] at (.045,-.22) {$C$};\fi
      \path (q2) -- node[midway,lab,below=2pt] {$q$} (q3);
      \node[font=\small,inner sep=0pt] at (0,-2.73) {\titletext};
    \end{scope}
  }
\end{tikzpicture}%
}
\caption{An initial partition of the dodecahedral graph. We mark $y_Cx_C$ in (a) and start with $T=F_2$ in (b). When we add $z_C\to y_C$, $T$ already contains the other four edges of $C$, so we delete $y_Cx_C$. In (c), the solid edges form $T_0$ and the dashed edges form $R_0$. The two exchanged edges are shown in bold.}
\label{fig:initial-partition}
\end{figure}
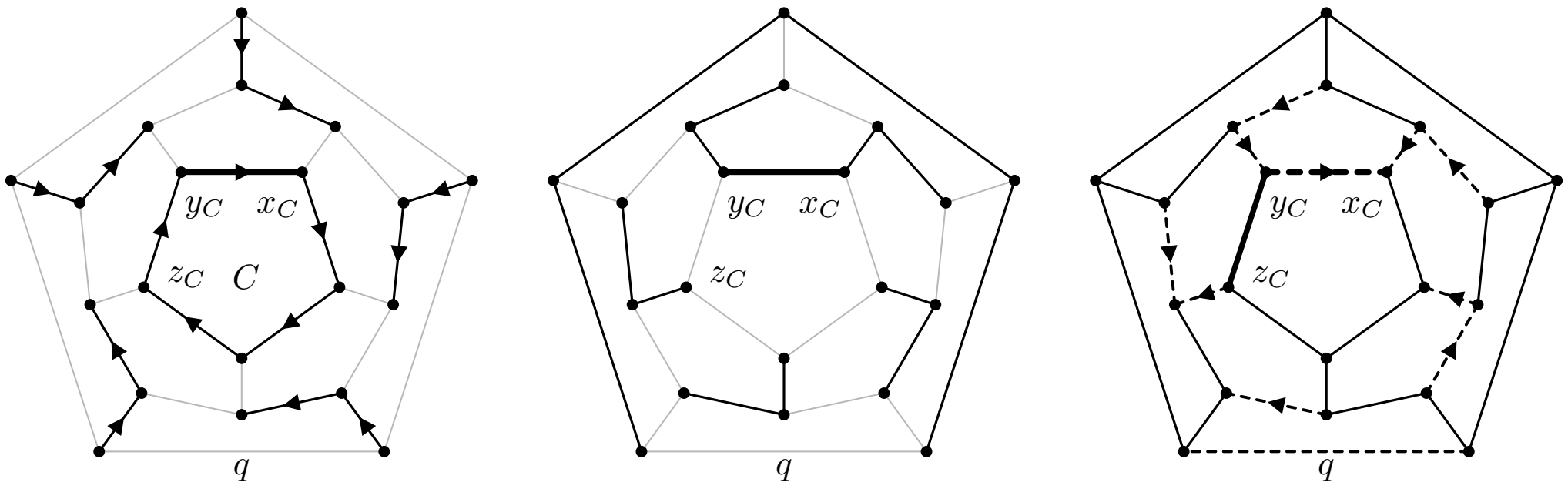

Now let $F_1=G_1-M$, and let $F_2$ be the spanning subgraph of $G-q$ with edge set $E(G_2)\cup M\cup E(Q-q)$.
Since $M$ contains one edge of each cycle of $G_1$, $F_1$ is a forest. By Claim~\ref{clm:one-two}, every vertex has indegree at most $1$ in $F_1$.
By Claim~\ref{clm:marked}, the edges in $E(G_2)\cup M$ form a forest. Since each outer vertex is isolated in $G_2$ and lies on no cycle of $G_1$, it is also isolated in $G_2\cup M$.
Thus adding the path $Q-q$ does not create a cycle, so $F_2$ is a forest.

Since $q$ lies on $Q$, $G-q$ is connected. Applying Lemma~\ref{lem:extend} to $G-q$ with $F_1$ and $F_2$, we obtain a spanning tree $T_0$ containing $F_1$. Let $R_0=G-E(T_0)$. The lemma gives an orientation of $R_0-q$ in which the outdegree of each vertex is at most its indegree in $F_1$ and hence at most $1$ (see Figure~\ref{fig:initial-partition}).
If $v$ has outdegree $1$ in $R_0-q$, then $v$ is the head of an edge $e$ of $F_1$. Since $F_1\subseteq T_0$ and $F_1\subseteq G_1$, the edge $e$ belongs to $T_0$ and satisfies $w_O(v,e)=3$.
Since every outer vertex has indegree $0$ in $F_1$, every outer vertex has outdegree $0$ in $R_0-q$. Both ends of each edge of $Q-q$ are outer, so $E(Q-q)\subseteq E(T_0)$. Thus $E(R_0-q)\subseteq E(G_2)\cup M$. In particular, $R_0-q$ is a forest in which both ends of $q$ are isolated. Hence $R_0$ is a forest whose only outer edge is $q$.
\end{proof}

\subsection{Edge exchanges}\label{subsec:exchanges}

We are now ready to prove Theorem~\ref{thm:pent}. Starting with the partition given by Proposition~\ref{prop:initial}, we adapt an edge exchange used by Mies and Moore~\cite[proof of Lemma~3.3]{MMOverfull}.

\begin{proof}[Proof of Theorem~\ref{thm:pent}]
Fix an outer edge $q$ of $G$. Let $T_0$, $R_0$, and the orientation of $R_0-q$ be as in Proposition~\ref{prop:initial} applied to $G$, $O$, and $q$. Throughout the proof, the head and the tail of an edge refer to its direction in $R_0-q$. All weights refer to $O$.
Let $e=u\to v$ be an edge of $R_0-q$. By Proposition~\ref{prop:initial}, there is an edge $e'$ of $T_0$ incident with $u$ such that $w_O(u,e')=3$. Since the weights at an outer vertex sum to $1$, $u$ is an inner vertex. Thus $w_O(u,e)\le 5-w_O(u,e')=2$.
Since $q$ is the only outer edge of $R_0$, $e$ is inner. Hence $w_O(v,e)=3-w_O(u,e)\ge1$. Every inner edge has weight $0$ at each outer endpoint, so $v$ is also inner. In particular, every outer vertex is isolated in $R_0-q$.

Let $A$ be the set of vertices $a$ such that $w_O(a,e)=2$ for some edge $e$ leaving $a$ in $R_0-q$. We first show that every vertex of $A$ is a leaf of $R_0$. Take $a\in A$. Since $a$ has outdegree at most $1$ in $R_0-q$, there is a unique edge $e$ leaving $a$ in $R_0-q$. By Proposition~\ref{prop:initial}, there is an edge $e'$ of $T_0$ such that $w_O(a,e')=3$. Since $w_O(a,e)+w_O(a,e')=5$, every other edge incident with $a$ has weight $0$ at $a$. As every edge of $R_0-q$ has positive weight at its head, no edge of $R_0-q$ enters $a$. Since $q$ is not incident with $a$, we have $d_{R_0}(a)=1$.
In particular, no edge of $R_0$ joins two vertices of $A$, since the head of such an edge would belong to $A$. Thus $G[A]$ is a subgraph of $T_0$ and hence is a forest.

Let $R_1$ be the forest obtained from $R_0$ by deleting all edges incident with $A$. For each $a\in A$, choose a neighbor $v_a$ of $a$ in $G$ so that the edges $av_a$ are distinct. Let $R$ be the graph obtained from $R_1$ by adding the edges $av_a$ for all $a\in A$. Note that we obtain $R_0$ by choosing for each $a\in A$ the unique edge of $R_0$ incident with $a$.

We first claim that $R$ is a forest for any such choice of the edges $av_a$. Suppose to the contrary that $R$ contains a cycle $C$. Since $R-A=R_1-A$ and both $R_1$ and $G[A]$ are forests, $C$ contains an edge $xa$ with $x\notin A$ and $a\in A$. Since $a$ is isolated in $R_1$ and $x\notin A$, the edge $xa$ was chosen by $a$. Let $ab$ be the other edge of $C$ incident with $a$. Since $ab\notin E(R_1)$ and $a$ has already chosen $xa$, the edge $ab$ was chosen by $b$. In particular, $b\in A$. Repeating this argument along $C$ from $a$ through $b$ to $x$, we see that $x$ must have chosen the last edge of $C$, contrary to $x\notin A$.

Following Mies and Moore~\cite[Definition~2.3]{MMOverfull}, let $s(R)=\sum_{v\in V(G)}\max\{d_R(v)-3,0\}$. Among all such forests $R$ for which $T=G-E(R)$ is a spanning tree of $G$, choose one minimizing $s(R)$.
Such a choice is possible since $G-E(R_0)=T_0$. We will show that $\Delta(R)\le3$.
To decrease the degree of a vertex $x$ in $R$, we will replace an edge $ax$ chosen by some $a\in A$ with another edge $ay$.
This increases the degree of $y$ by $1$.
If $d_R(y)\ge3$, then we will decrease the degree of $y$ by $1$ in the next exchange.
To ensure that the exchanges terminate, we will order the vertices of degree at least $3$ in $R$ so that $y$ precedes $x$ whenever $d_R(y)\ge3$.
We first prove the following inequality.

\begin{claim}\label{clm:bipartite}
For every nonempty bipartite subgraph $H$ of $G$,
$\displaystyle\sum_{v\in V(H)}d_{R_1}(v)+2|A\cap V(H)|<3|V(H)|-|E(H)|$.
\end{claim}

\begin{proof}
It suffices to prove the inequality for each component of $H$. Thus we may assume that $H$ is connected. Let $n$, $m$, and $r$ be the numbers of vertices, edges, and faces of $H$, respectively.
For each $v\in V(G)$, let $o(v)$ be the number of edges $e$ incident with $v$ such that $w_O(v,e)$ is odd. Since the sum of the weights at $v$ is either $1$ or $5$, $o(v)$ is odd. Moreover, for each edge $e=uv$, the sum $w_O(u,e)+w_O(v,e)$ is either $1$ or $3$. Thus $e$ is counted in exactly one of $o(u)$ and $o(v)$.

We first show that $\sum_{v\in V(H)}o(v)\ge m+r$. Let $f$ be a face of $H$. Each edge in $E_G(f)$ is counted in $o(v)$ for exactly one vertex $v$ in $V_G(f)$ or on the boundary of $f$. Conversely, for each $v\in V_G(f)$, every edge counted in $o(v)$ belongs to $E_G(f)$. Hence the number of edges in $E_G(f)$ counted at vertices of $H$ is
$\displaystyle
 |E_G(f)|-\sum_{v\in V_G(f)}o(v)
 \equiv |E_G(f)|-|V_G(f)|
 \equiv \ell_H(f)-5\equiv 1\pmod 2$,
where the first congruence holds since each $o(v)$ is odd and the second follows from Lemma~\ref{lem:region}. The last congruence holds since $H$ is bipartite and hence $\ell_H(f)$ is even.
Thus for each face $f$ of $H$, at least one edge in $E_G(f)$ is counted at a vertex of $H$. The sets $E_G(f)$ partition $E(G)\setminus E(H)$, so these $r$ edges are distinct. Counting also the $m$ edges of $H$, we obtain $\sum_{v\in V(H)}o(v)\ge m+r$.

We next show that $d_{R_1}(v)\le (5-o(v))/2$ for each $v\in V(G)$. If $v$ is an outer vertex, then $o(v)=1$ since the weights at $v$ sum to $1$. Moreover, $d_{R_1}(v)\le1$ since $v$ is isolated in $R_0-q$. Thus we may assume that $v$ is an inner vertex.
Let $t(v)$ be the number of edges $e$ incident with $v$ in $G$ such that $w_O(v,e)\ge2$. The weights at $v$ sum to $5$ and belong to $\{0,1,2,3\}$. Subtracting $1$ from each odd weight at $v$ leaves $2$ on each edge counted in $t(v)$ and $0$ on every other edge. Thus $2t(v)=5-o(v)$, and it remains to show that $d_{R_1}(v)\le t(v)$.
Let $e=u\to v$ be an edge of $R_1-q$. Since $e$ belongs to $R_0-q$, we have $w_O(u,e)\le2$. Moreover, $u\notin A$ since every vertex of $A$ is isolated in $R_1$. As $e$ leaves $u$, the definition of $A$ gives $w_O(u,e)\ne2$. Hence $w_O(u,e)\le1$ and $w_O(v,e)=3-w_O(u,e)\ge2$. Thus every edge of $R_1-q$ entering $v$ is counted in $t(v)$.
Since $v$ is inner, $q$ is not incident with $v$. If no edge of $R_1-q$ leaves $v$, then all $d_{R_1}(v)$ edges of $R_1$ incident with $v$ enter $v$, and so $d_{R_1}(v)\le t(v)$. Otherwise, $v$ has outdegree one in $R_1-q$, since it has outdegree at most one in $R_0-q$. The other $d_{R_1}(v)-1$ edges enter $v$. By Proposition~\ref{prop:initial}, some edge $e'$ of $T_0$ satisfies $w_O(v,e')=3$. Since $e'$ is counted in $t(v)$ and does not belong to $R_1$, we have $t(v)\ge(d_{R_1}(v)-1)+1=d_{R_1}(v)$.

For $v\in A$, the only positive weights at $v$ are $2$ and $3$. Thus $o(v)=1$. Since $v$ is isolated in $R_1$, we have $d_{R_1}(v)+2=(5-o(v))/2$. By summing over $V(H)$ and using $\sum_{v\in V(H)}o(v)\ge m+r$ and Euler's formula $n-m+r=2$, we obtain
$\sum_{v\in V(H)}d_{R_1}(v)+2|A\cap V(H)|
 \le \frac12\sum_{v\in V(H)}(5-o(v))
 \le \frac{5n-m-r}{2}
 =3n-m-1$.
\end{proof}

\begin{claim}\label{clm:order}
The vertices of degree at least three in $R$ can be ordered as $x_1,\ldots,x_k$ so that for each $i$ there is a vertex $a_i\in A$ with $v_{a_i}=x_i$ and $N_G(a_i)\cap\{x_i,\ldots,x_k\}=\{x_i\}$.
\end{claim}

\begin{proof}
Let $X=\{x\in V(G):d_R(x)\ge3\}$ and $k=|X|$. For $i=1,\ldots,k$, we choose $x_i$ from the set $X_i=X\setminus\{x_1,\ldots,x_{i-1}\}$ of remaining vertices.
Let $B_i=\{a\in A\setminus X_i:v_a\in X_i\}$. We will show that some $a\in B_i$ has $v_a$ as its only neighbor in $X_i$.
Recall that $R$ is obtained from $R_1$ by adding the edges $av_a$ for $a\in A$. If $a\in A\cap X_i$, then $av_a$ contributes at most two to the degree sum over $X_i$. If $a\in B_i$, then only $v_a$ belongs to $X_i$, so $av_a$ contributes exactly one. For every other $a\in A$, neither end of $av_a$ belongs to $X_i$. Since $d_R(x)\ge3$ for each $x\in X_i$, we have
$3|X_i|\le\sum_{x\in X_i}d_R(x)
 \le\sum_{x\in X_i}d_{R_1}(x)+2|A\cap X_i|+|B_i|$.

Suppose to the contrary that there is no $a\in B_i$ such that $N_G(a)\cap X_i=\{v_a\}$. For each $a\in B_i$, we have $v_a\in N_G(a)\cap X_i$, and so we may choose another neighbor $v_a'$ of $a$ in $X_i$.
Let $H$ be the bipartite subgraph of $G$ with vertex set $X_i\cup B_i$ and edges $av_a$ and $av_a'$ for each $a\in B_i$. Since $X_i\ne\emptyset$, $H$ is nonempty even if $B_i=\emptyset$. By construction, $|E(H)|=2|B_i|$. Moreover, $|A\cap V(H)|=|A\cap X_i|+|B_i|$ since $B_i\subseteq A\setminus X_i$. Since every vertex of $B_i$ is isolated in $R_1$, it follows from Claim~\ref{clm:bipartite} that
$\sum_{x\in X_i}d_{R_1}(x)+2|A\cap X_i|+2|B_i|
 <3(|X_i|+|B_i|)-2|B_i|=3|X_i|+|B_i|$,
which is a contradiction.
Choose $a_i\in B_i$ such that $N_G(a_i)\cap X_i=\{v_{a_i}\}$ and let $x_i=v_{a_i}$. Then $x_i\in X_i$ and $X_{i+1}=X_i\setminus\{x_i\}$. Repeating this for $i=1,\ldots,k$ gives an ordering of $X$. Since $X_i=\{x_i,\ldots,x_k\}$, we have $N_G(a_i)\cap\{x_i,\ldots,x_k\}=\{x_i\}$ for each $i$.
\end{proof}

Let $x_1,\ldots,x_k$ and $a_1,\ldots,a_k$ be as in Claim~\ref{clm:order}. Note that the $a_i$ are distinct.
Suppose for a contradiction that $\Delta(R)\ge4$. Choose $i$ such that $d_R(x_i)\ge4$. Let $a_iy$ be the first edge on the path in $T$ from $a_i$ to $x_i$. Since $a_ix_i\in E(R)$, we have $y\ne x_i$. Adding $a_ix_i$ to $T$ creates a unique cycle containing $a_iy$. Thus $T':=T-a_iy+a_ix_i$ is a spanning tree of $G$.
We have $G-E(T')=R-a_ix_i+a_iy$, so only $a_i$ changes its choice, from $x_i$ to $y$. Since $a_iy\in E(T)$ and every previously chosen edge belongs to $R$, the chosen edges are still distinct. Hence $G-E(T')$ is a forest. Replacing $a_ix_i$ with $a_iy$ in $R$ decreases the degree of $x_i$ by one and increases that of $y$ by one. All other degrees remain unchanged.

If $d_R(y)\le2$, we stop. Otherwise $y=x_j$ for some $j$. Since $y$ is a neighbor of $a_i$ distinct from $x_i$, Claim~\ref{clm:order} implies that $j<i$. In this case we repeat the exchange at $a_j$ in $T'$. Let $a_jy'$ be the first edge on the path in $T'$ from $a_j$ to $x_j$. As above, $T'':=T'-a_jy'+a_jx_j$ is a spanning tree of $G$ and $G-E(T'')$ is a forest.
For each subsequent exchange we use the spanning tree obtained in the preceding exchange. We stop as soon as an exchange increases the degree of a vertex $z$ with $d_R(z)\le2$, where $R$ is the original forest. By Claim~\ref{clm:order}, if we continue after an exchange at $a_j$, the next exchange is at $a_\ell$ for some $\ell<j$. Thus no vertex $a_j$ is used twice, so $a_j$ still chooses $x_j$ when we perform the exchange at $a_j$. Since the indices strictly decrease, we stop after at most $i$ exchanges.

Let $R'$ be the forest obtained after the last exchange. Whenever an exchange increases the degree of $x_j$, the next exchange decreases its degree by one. Thus $d_{R'}(x_i)=d_R(x_i)-1$, $d_{R'}(z)=d_R(z)+1$, and $d_{R'}(v)=d_R(v)$ for every $v\notin\{x_i,z\}$. Since $d_R(x_i)\ge4$ and $d_R(z)\le2$, we have $s(R')=s(R)-1$. This contradicts the choice of $R$. Therefore $\Delta(R)\le3$.
\end{proof}

\section{Prescribed vertices and two counterexamples}\label{sec:remarks}

Bassa et al.~\cite{Bassa} showed that a plane graph of girth $10$ can be decomposed into a forest and a matching in which two prescribed vertices are isolated, provided that they lie on a common face and are at distance $5$ in the graph.
We adapt their approach to prove Corollary~\ref{cor:cofacial}, which allows any distance.

\begin{proof}[Proof of Corollary~\ref{cor:cofacial}]
Choose the outer face of $G$ so that both prescribed vertices $u$ and $v$ lie on its boundary. Since $G$ has girth at least $5$, there is at most one path of length at most $2$ between $u$ and $v$. If such a path exists, then let $wv$ be its last edge and let $G'=G-wv$. Otherwise, let $G'=G$. Then every path between $u$ and $v$ in $G'$ has length at least $3$.

Let $G''$ be the graph obtained by identifying all copies of $u$ and all copies of $v$ from eight copies of $G'$.
Since $u$ and $v$ are still outer vertices of $G'$, we can draw the eight copies in disks meeting only at $u$ and $v$. Thus $G''$ is planar. A cycle of $G''$ using edges of more than one copy of $G'$ consists of two paths between $u$ and $v$ in distinct copies.
Each path has length at least $3$, and so $G''$ has girth at least $5$.

By Theorem~\ref{thm:main}, $E(G'')$ can be partitioned into two forests $F$ and $H$ with $\Delta(H)\le3$. Since $d_H(u)+d_H(v)\le6$, at most six copies of $G'$ contain an edge of $H$ incident with $u$ or $v$.
Moreover, at most one copy of $G'$ contains a path in $F$ between $u$ and $v$, since two such paths in distinct copies would form a cycle in $F$. Hence we can choose a copy $G^*$ of $G'$ in which $H$ has no edge incident with $u$ or $v$ and $F$ has no path between $u$ and $v$. Restrict $F$ and $H$ to $G^*$.

Then $F$ contains every edge of $G'$ incident with $u$ or $v$, and $u$ and $v$ lie in different components of $F$. If we deleted $wv$, then either $w=u$ or $uw\in E(F)$. Thus $w$ lies in the component of $F$ containing $u$, so we can add $wv$ to $F$ without creating a cycle. Now $F$ contains every edge of $G$ incident with $u$ or $v$. Since $G$ is connected, we can extend $F$ to a spanning tree of $G$ using edges of $H$.
\end{proof}

Recall that Mies and Moore~\cite{MM24} proved that the edges of every planar graph of girth at least $5$ can be partitioned into two forests $F$ and $H$ such that each component of $H$ has at most four edges. The following theorem answers Question~\ref{q:three} in the negative and shows that four is best possible.

\begin{theorem}\label{thm:sharp}
There is a planar graph $G$ of girth $5$ on $167$ vertices such that for every forest $F$ in $G$, some component of $G-E(F)$ has at least four edges.
\end{theorem}

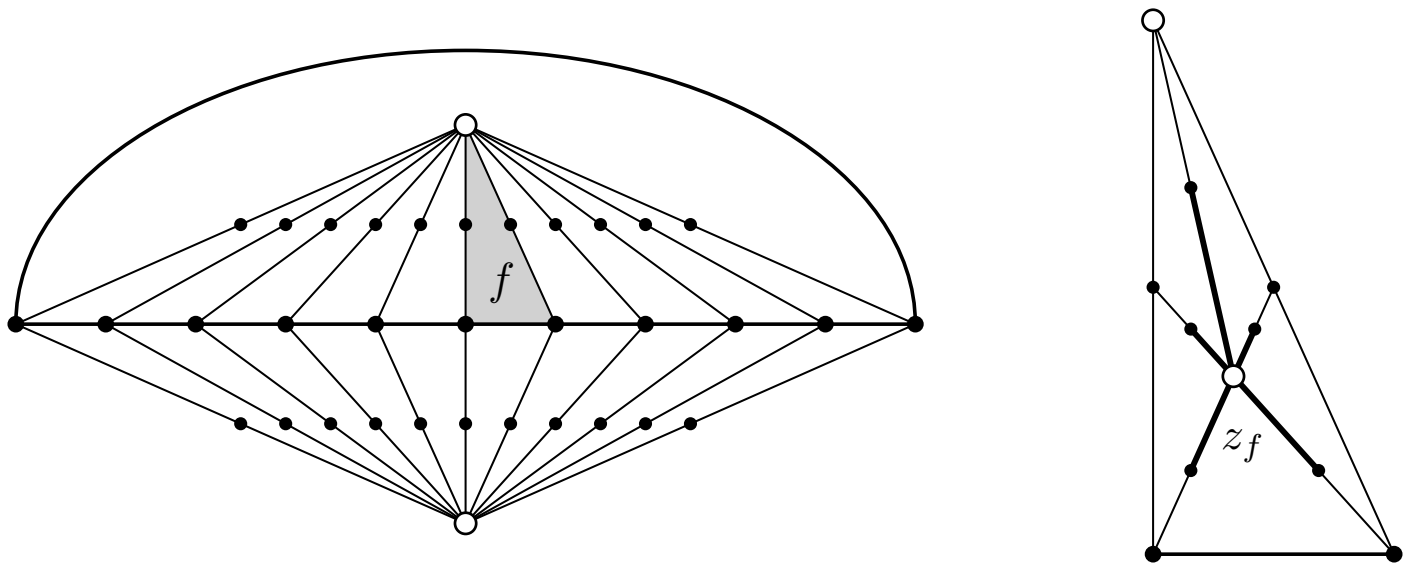
\begin{figure}
\centering
\scalebox{\figurescale}{%
\begin{tikzpicture}[
    line cap=round,line join=round,
    cycle edge/.style={line width=.8pt},
    old edge/.style={line width=.45pt},
    vertex/.style={circle,fill=black,inner sep=0pt,minimum size=3.7pt},
    division/.style={vertex,minimum size=2.9pt},
    face vertex/.style={circle,draw=black,fill=white,line width=.6pt,
                        inner sep=0pt,minimum size=4.7pt}]
  \coordinate (a) at (0,1.55);
  \coordinate (b) at (0,-1.55);
  \foreach \i in {0,...,10}
    \coordinate (v\i) at ({.70*(\i-5)},0);
  \fill[black!18] (a) -- (v5) -- (v6) -- cycle;
  \draw[cycle edge] (v0) -- (v10) arc (0:180:3.5 and 2.13);
  \foreach \i in {0,...,10}{
    \foreach \p in {a,b}
      \draw[old edge] (\p) -- node[division,midway] {} (v\i);
    \node[vertex] at (v\i) {};
  }
  \foreach \p in {a,b} \node[face vertex] at (\p) {};
  \node[inner sep=0pt] at (.28,.32) {\small $f$};
  \coordinate (p3) at (5.35,-1.79);
  \coordinate (p2) at ($(p3)+2.68*(v6)-2.68*(v5)$);
  \coordinate (p0) at ($(p3)+2.68*(a)-2.68*(v5)$);
  \coordinate (p1) at ($(p0)!.5!(p2)$);
  \coordinate (p4) at ($(p0)!.5!(p3)$);
  \coordinate (z) at (barycentric cs:p0=1,p2=1,p3=1);
  \draw[old edge] (p2) -- (p0) -- (p3);
  \draw[cycle edge] (p3) -- (p2);
  \foreach \i in {0,...,4}{
    \path (z) -- coordinate[pos=.53] (x\i) (p\i);
    \draw[old edge] (x\i) -- (p\i);
    \draw[line width=1.3pt] (z) -- (x\i);
    \node[division] at (x\i) {};
  }
  \foreach \i in {2,3} \node[vertex] at (p\i) {};
  \foreach \i in {1,4} \node[division] at (p\i) {};
  \foreach \p in {p0,z} \node[face vertex] at (\p) {};
  \node at ($(z)+(278:.55)$) {\small $z_f$};
\end{tikzpicture}%
}
\caption{The graph $G_0$ and the construction in the shaded face $f$. The thick edges on the left are the $11$-cycle $C$. The five edges incident with $z_f$ form a component of $G-V(G_0)$.}
\label{fig:sharp}
\end{figure}

\begin{proof}
Let $C$ be an $11$-cycle. In each of the two faces $f$ of $C$, place a vertex $z_f$ and join it to every vertex on the boundary of $f$. Subdivide each new edge once, and let $G_0$ be the resulting plane graph. Then $G_0$ has $35$ vertices and $55$ edges, and each face of $C$ is divided into $11$ pentagons.
Obtain $G$ from $G_0$ by applying the same construction to each of its $22$ faces, including the outer face (see Figure~\ref{fig:sharp}).
As in Section~\ref{sec:prelim}, $G$ is a pentangulation of girth $5$ with $35+6\cdot22=167$ vertices and $55+10\cdot22=275$ edges.

Let $F$ be a forest in $G$, and suppose that each component of $H=G-E(F)$ has at most three edges. Since $G$ has girth $5$, $H$ is a forest. At most $166$ edges of $G$ and at most $34$ edges of $G_0$ belong to $F$. Thus $H$ has at least $275-166=109$ edges, of which at least $55-34=21$ belong to $G_0$.
Since $H[V(G_0)]$ is a forest on $35$ vertices with at least $21$ edges, it has at most $35-21=14$ components, including isolated vertices. Each component of $H$ meeting $V(G_0)$ contains at least one component of $H[V(G_0)]$, so there are at most $14$ such components of $H$.

Every edge of $G$ with both ends outside $V(G_0)$ joins a vertex $z_f$ to one of the five subdivision vertices added in the face $f$ of $G_0$. Hence every nontrivial component of $H$ disjoint from $V(G_0)$ contains one of the $22$ vertices $z_f$. No two such components contain the same $z_f$, so at most $14+22=36$ components of $H$ contain an edge. It follows that $|E(H)|\le3\cdot36=108$, a contradiction.
\end{proof}

Kim et al.~\cite{KKWWZ} showed that the edges of every planar graph of girth at least $6$ can be partitioned into two forests $F$ and $H$ such that each component of $H$ has at most two edges. In particular, $H$ is a star forest.
The following theorem answers Question~\ref{q:star} in the negative and disproves the corresponding conjecture in~\cite{MM24}.

\begin{theorem}\label{thm:star}
There is a planar graph $G$ of girth $5$ on $85$ vertices such that $E(G)$ cannot be partitioned into a forest and a star forest.
\end{theorem}

\begin{proof}
Let $v_1v_2\ldots v_8v_1$ be an $8$-cycle. In one of its two faces, add the edge $v_1v_5$. In the other face, place a vertex $z$ and join it to each $v_i$.
Subdivide each edge $zv_i$ once, naming the new vertex $u_i$, and let $G_0$ be the resulting planar graph. Then $G_0$ has $17$ vertices and $25$ edges. Moreover, $G_0$ has girth $5$.
Choose a plane embedding of $G_0$ so that $z$ lies on the outer face.
We can then draw five vertex-disjoint copies of $G_0$ and join the five copies of $z$ by a $5$-cycle $C$ without any crossings (see Figure~\ref{fig:star}). Let $G$ be the resulting plane graph. Since each copy of $G_0$ meets $C$ in exactly one vertex, every cycle of $G$ other than $C$ is contained in one copy of $G_0$. Thus $G$ has girth $5$ and $5\cdot17=85$ vertices.

\begin{figure}
\centering
\scalebox{\figurescale}{%
\begin{tikzpicture}[
    line cap=round,line join=round,
    vertex/.style={circle,fill=black,inner sep=0pt,minimum size=3.7pt},
    division/.style={vertex,minimum size=2.9pt},
    root/.style={circle,draw=black,fill=white,line width=.6pt,
                 inner sep=0pt,minimum size=4.7pt},
    cycle edge/.style={line width=.8pt},spoke/.style={line width=.45pt}]
  \def\drawcopy{%
    \coordinate (z) at (0,0);
    \foreach \i in {1,...,8}{
      \coordinate (v\i) at ({.65*(\i-4.5)},1.85);
      \coordinate (u\i) at ($(z)!.60!(v\i)$);
      \draw[spoke] (z) -- (v\i);
      \node[division] at (u\i) {};
    }
    \draw[cycle edge] (v1) -- (v8) arc (0:180:2.275 and 1.37);
    \draw[cycle edge] (v1) .. controls +(.45,.88) and +(-.45,.88) .. (v5);
    \foreach \i in {1,...,8} \node[vertex] at (v\i) {};
    \node[root] at (z) {};
  }
  \begin{scope}[yshift=-1.50cm]
    \drawcopy
    \node[below] at (z) {\small $z$};
    \node[left] at (v1) {\small $v_1$};
    \node[above right,inner sep=2.8pt] at (v5) {\small $v_5$};
    \node[right] at (v8) {\small $v_8$};
    \node[below left,inner sep=1.5pt] at (u1) {\small $u_1$};
  \end{scope}
  \begin{scope}[xshift=6.30cm,scale=.46,
      vertex/.append style={minimum size=2.5pt},
      division/.append style={minimum size=1.9pt},
      root/.append style={minimum size=3.9pt},
      cycle edge/.style={line width=.48pt},spoke/.style={line width=.32pt}]
    \draw[line width=1pt] (90:1.97) -- (162:1.97) -- (234:1.97)
      -- (306:1.97) -- (18:1.97) -- cycle;
    \node at (0,0) {\small $C$};
    \foreach \j in {0,...,4}{
      \begin{scope}[rotate=72*\j,shift={(0,1.97)}]
        \drawcopy
      \end{scope}
    }
  \end{scope}
\end{tikzpicture}%
}
\caption{The graphs $G_0$ and $G$ in the proof of Theorem~\ref{thm:star}. The five copies of $z$ form $C$.}
\label{fig:star}
\end{figure}
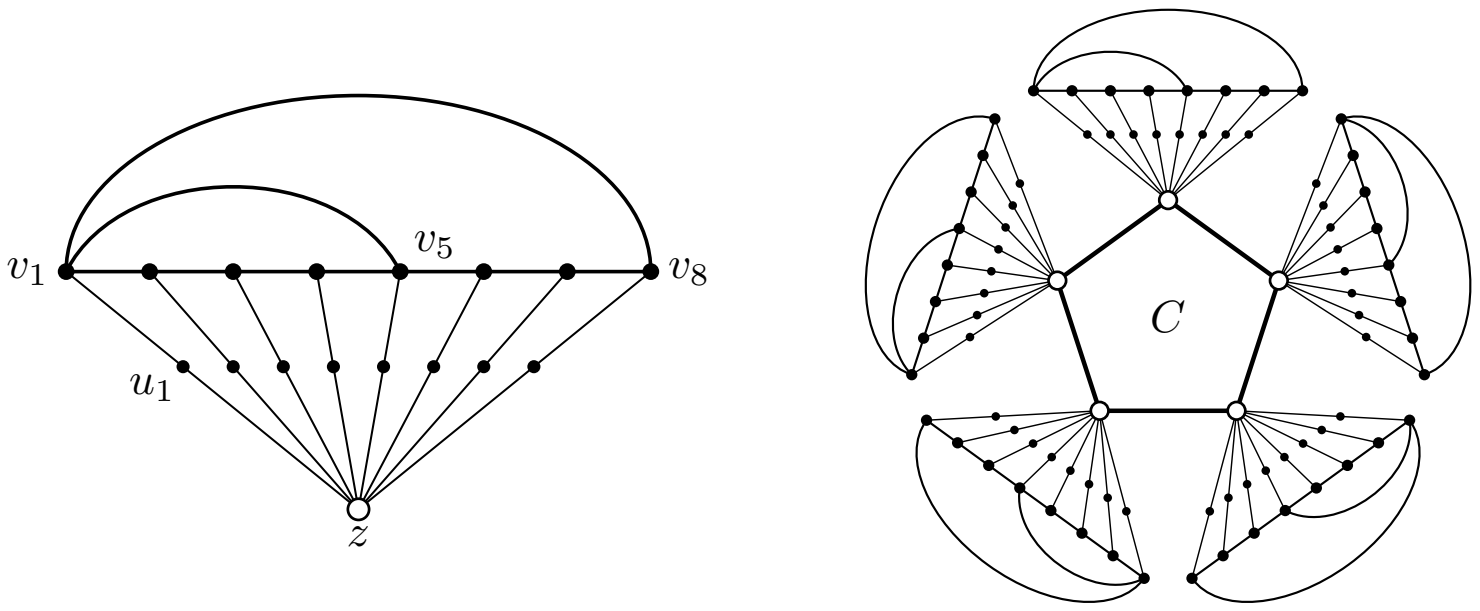

Suppose to the contrary that $E(G)$ can be partitioned into a forest $F$ and a star forest $H$. Since $F$ is a forest, some edge $xy$ of $C$ belongs to $H$. Let $G_x$ and $G_y$ be the copies of $G_0$ containing $x$ and $y$, respectively.
If $H$ contains an edge $xx'$ of $G_x$ and an edge $yy'$ of $G_y$, then $x'xyy'$ is a path of length $3$ in $H$, which is impossible since each component of $H$ is a star. Thus we may assume that every edge of $G_x$ incident with $x$ belongs to $F$.
Let $H_x=H[V(G_x)]$. Then $x$ is isolated in $H_x$. Since $F[V(G_x)]$ is a forest on $17$ vertices, at most $16$ of the $25$ edges of $G_x$ belong to $F$. Thus $H_x$ is a forest on $17$ vertices with at least $25-16=9$ edges, so it has at most $17-9=8$ components.
Label the vertices of $G_x$ as in $G_0$ with $x$ in place of $z$. Since $x$ is isolated in $H_x$, the eight vertices $u_1,\ldots,u_8$ lie in at most seven components of $H_x$. Hence two of them, say $u_i$ and $u_j$, lie in the same component of $H_x$. Since this component is a star and $u_i$ and $u_j$ are not adjacent, they have a common neighbor in $H_x$. However, the only common neighbor of $u_i$ and $u_j$ in $G_x$ is $x$, contradicting the fact that $x$ is isolated in $H_x$.
\end{proof}

Neither of the two decomposition properties implies the other, even for planar graphs of girth $5$.
Indeed, the graph constructed in the proof of Theorem~\ref{thm:sharp} admits a partition into a forest $F$ and a star forest $H$. Put one edge of the $11$-cycle $C$ in $H$ and the other ten in $F$. In each of the two steps, put the edges incident with each new vertex $z_f$ in $H$ and the other new edges in $F$. Thus each step adds disjoint stars on new vertices to $H$ and pendant edges to $F$.

The graph constructed in the proof of Theorem~\ref{thm:star} admits a partition into two forests $F$ and $H$ such that each component of $H$ has at most three edges. Put one edge of the $5$-cycle $C$ in $H$ and, in each copy of $G_0$, put $v_1v_2$, $v_5v_6$, and all eight edges $u_iv_i$ in $H$. Put all remaining edges in $F$. Each nontrivial component of $H$ is a single edge or a path of length $3$. The four edges of $F$ on $C$ together with all the edges $zu_i$ form a tree. In each copy of $G_0$, the other edges of $F$ form the path $v_2v_3v_4v_5v_1v_8v_7v_6$.

\section*{Acknowledgments}
Ilkyoo Choi was supported by the Hankuk University of Foreign Studies Research Fund, the National Research Foundation of Korea (NRF) grant funded by the Korea government (MSIT) (RS-2025-23324220), Institute for Basic Science (IBS-R029-C1), and the Korea Institute for Advanced Study (KIAS) grant funded by the Korea government.
Hojin Chu was supported by a KIAS Individual Grant (CG101801) at the Korea Institute for Advanced Study.

\subsection*{Declaration of LLM use}
The authors used OpenAI's models to assist with mathematical exploration and argument refinement.
The authors themselves verified all mathematical arguments, revised the exposition, and take full responsibility for the contents of the article.

\end{document}